\documentclass[12pt,a4paper]{amsart}

\usepackage[utf8]{inputenc}
\usepackage[T1]{fontenc}
\usepackage[english]{babel}
\usepackage{cite}

\usepackage{indentfirst}
\usepackage{amssymb}
\usepackage{amsfonts}
\usepackage{amsmath}
\usepackage{amsthm}
\usepackage[top=2.5cm, bottom=2.5cm, left=2.5cm, right=2.5cm]{geometry}
\usepackage{amsopn}
\usepackage[colorlinks]{hyperref}
\usepackage{mathrsfs}
\usepackage{amsxtra}
\usepackage{color}
\usepackage{dsfont}
\usepackage[title,titletoc]{appendix}

\newcommand{\al}{\alpha}
\newcommand{\be}{\beta}

\newcommand{\om}{\omega}

\newcommand{\te}{\theta}
\newcommand{\ze}{\zeta}

\newcommand{\Ga}{\Gamma}

\theoremstyle{plain}
\newtheorem{thm}{Theorem}

\newtheorem{lem}[thm]{Lemma}
\newtheorem{prop}[thm]{Proposition}
\newtheorem{cor}[thm]{Corollary}

\theoremstyle{definition}

\newtheorem*{example*}{Example}

\newtheorem*{rem*}{Remark}
\newtheorem{rem}[thm]{Remark}

\newcommand{\de}{\delta}
\newcommand{\ve}{\varepsilon}
\newcommand{\Om}{\Omega}
\newcommand{\ga}{\gamma}
\newcommand{\Sd}{\mathbb{S}^{d-1}}

\newcommand{\R}{\mathbb{R}}

\newcommand{\Rplus}{\mathbb{R}^d_+}
\newcommand{\pv}{\text{P.V.}}

\DeclareMathOperator{\B}{B}

\DeclareSymbolFont{bbsymbol}{U}{bbold}{m}{n}
\DeclareMathSymbol{\ind}{\mathbin}{bbsymbol}{'061}

\title[Reverse fractional Hardy inequalities]{Reverse fractional Hardy inequalities and improvements of the classical weighted Hardy and Rellich inequalities}
\author[M{.} Kijaczko]{Micha\l{} Kijaczko}

\keywords{Hardy inequality, Rellich inequality, improved Hardy inequality, fractional Hardy inequality, Gagliardo seminorm, higher order Gagliardo seminorm, power weight, sharp constant}
\subjclass[2020]{Primary 46E35; Secondary 26D10, 26D15}

\address[ M.K.]{Faculty of Pure and Applied Mathematics\\ Wroc{\l}aw University 
	of Science and Technology\\
	Wybrze\.ze Wyspia\'nskiego 27,
	50-370 Wroc{\l}aw, Poland
}
\email{michal.kijaczko@pwr.edu.pl}

\begin{document}
\maketitle
\begin{abstract}
In this article, we establish the sharp constant in the one-dimensional inequality
$$
\int_{0}^{\infty}\int_{0}^{\infty}\frac{|u(x)-u(y)|^p}{|x-y|^{1+sp}}x^{\al}y^{\be}\,dy\,dx\le C\int_{0}^{\infty}|u'(x)|^p x^{p(1-s)+\al+\be}dx.
$$
This result may be viewed as complementary to the fractional Hardy inequality. As a direct consequence, we derive a family of inequalities that interpolate between $\int_{0}^{\infty}|u'(x)|^px^{\ga}\,dx$ and $\left(\tfrac{|p-1-\ga|}{p}\right)^p\int_{0}^{\infty}|u(x)|^p x^{\ga-p}\,dx$ and improve the classical Hardy inequality. We also obtain an analogous result for the half-space in $\R^d$. 

Moreover, we extend our one-dimensional Hardy inequalities to the case of higher order fractional Gagliardo seminorms generated by symmetric differences. As a corollary, we obtain an improved one-dimensional weighted Rellich inequality, under suitable assumptions on the exponent of the weight. 
\end{abstract}
\section{Introduction}
\subsection{One-dimensional Hardy inequalities}
Hardy inequalities play a central role in mathematical analysis, due to their profound connections with various fields, such as partial differential equations, mathematical physics, probability theory and stochastic processes, spectral theory, and the calculus of variations. Recall that the one-dimensional Hardy inequality has the form 
\begin{equation}\label{classical Hardy}
\int_{0}^{\infty}|u'(x)|^p\,dx\ge\left(\frac{p-1}{p}\right)^p\int_{0}^{\infty}\frac{|u(x)|^p}{x^p}dx,\quad p>1.
\end{equation}
A weighted version of the above inequality is also available and reads as follows
\begin{equation}\label{classical weighted Hardy}
\int_{0}^{\infty}|u'(x)|^px^{\ga}\,dx\ge\left(\frac{|p-1-\ga|}{p}\right)^p\int_{0}^{\infty}\frac{|u(x)|^p}{x^{p-\ga}}dx,
\end{equation}
where we assume that $p\ge 1$, $\ga\in\R$ and $u\in C_c^1((0,\infty))$. The constant $\left(\frac{|p-1-\ga|}{p}\right)^p$ in \eqref{classical weighted Hardy} is sharp, meaning that it cannot be replaced by any larger one. 

The Hardy inequality has given rise to countless variants and generalisations. Among these, in particular, are fractional Hardy inequalities. The one-dimensional sharp weighted fractional Hardy inequality
\begin{equation}\label{weighted fractional Hardy one dimension}
\int_{0}^{\infty}\int_{0}^{\infty}\frac{|u(x)-u(y)|^p}{|x-y|^{1+sp}}x^{\al}y^{\be}\,dy\,dx\ge \mathcal{D}_{1,s,p}^{\al,\be}\int_{0}^{\infty}\frac{|u(x)|^p}{x^{sp-\al-\be}}\,dx    
\end{equation}
was obtained by Dyda and Kijaczko in \cite[Theorem 1]{MR4705882}. Here $\al,\be\in(-1,sp)$, $u\in C_c^1\left((0,\infty)\right)$, and the sharp constant equals\footnote{Originally, in \cite{MR4705882}, the weighted fractional Hardy inequality is stated with an additional assumption $\al+\be\in(-1,sp)$. However, this is not needed, as this inequality can be proved in a different way, similarly as in the proof of Theorem \ref{Thm: fractional Rellich}. The constant $\mathcal{D}_{1,s,p}^{\al,\be}$ is finite if and only if $\al,\be\in (-1,sp)$.}
\begin{equation}\label{sharp weighted fractional constant}
\mathcal{D}_{1,s,p}^{\al,\be}=\int_{0}^{1}\frac{\left(t^{\al}+t^{\be}\right)\left|1-t^{(sp-\al-\be-1)/p}\right|^p}{(1-t)^{1+sp}}\,dt.
\end{equation}

In the unweighted case $\al=\be=0$, this inequality was first established by Bogdan and Dyda \cite{MR2663757} for $p=2$ and generalised by Frank and Seiringer \cite{MR2723817} to all $p\ge 1$. Weighted Gagliardo seminorms, such as the one on the left-hand side of \eqref{weighted fractional Hardy one dimension}, have recently attracted considerable interest and have appeared in many works. For further information on weighted Gagliardo seminorms, weighted fractional Sobolev spaces and Hardy inequalities, we refer to \cite{MR4705882, MR4708667, MR4675974,MR4720167, MR4932272, MR3420496} and the references therein.

In this article, we are interested in a different variant of the fractional Hardy inequality, in which the Gagliardo seminorm is bounded from above by a weighted norm of the derivative of the given function. More precisely, in the book \cite[Chapter 5]{MR3676556} by Kufner, Persson and Samko, the following inequality is studied
\begin{equation}\label{ineq. Kufner Persson Samko}
 \int_{0}^{\infty}\int_{0}^{\infty}\frac{|u(x)-u(y)|^p}{|x-y|^{1+sp}}\,dy\,dx\le C_{s,p}\int_{0}^{\infty}|u'(x)|^px^{p(1-s)}dx.
\end{equation}
The authors show that \eqref{ineq. Kufner Persson Samko} holds for all $u\in C_c^1\left((0,\infty)\right)$ with 
\begin{equation}\label{Csp}
C_{s,p}=\frac{2}{ps^p(1-s)}
\end{equation}
and they claim that this constant is sharp. However, although this inequality is indeed valid, the optimality of the mentioned constant is \emph{not true}, unless $p=1$, as we will later see (Remark \ref{justification}). In fact, the desire to rectify this situation and to find an optimal constant in \eqref{ineq. Kufner Persson Samko} serves as the primary motivation for this research.

Our first main result, Theorem \ref{thm1} below, completely resolves this question in a general weighted setting. To formulate it, let us first define the constant
$$
\mathcal{F}_{p}^{\al,\be}=\int_{0}^{1}\frac{\left(t^{\al}+t^{\be}\right)\left(\log \frac{1}{t}\right)^p}{(1-t)^{2+\al+\be}}\,dt.
$$

\begin{thm}\label{thm1}
Let $0<s<1$, $p\ge 1$, $\al,\be\in(-1,sp)$. Let $u\in C_c^1((0,\infty))$. Then\\
(i) if $sp\ne1+\al+\be$, the following inequality holds
$$
\int_{0}^{\infty}\int_{0}^{\infty}\frac{|u(x)-u(y)|^p}{|x-y|^{1+sp}}x^{\al}y^{\be}\,dy\,dx\le \left(\frac{p}{|sp-\al-\be-1|}\right)^p\mathcal{D}_{1,s,p}^{\al,\be}\int_{0}^{\infty}|u'(x)|^p x^{p(1-s)+\al+\be}dx,
$$
(ii) if $sp=\al+\be+1$, the following inequality holds
$$
\int_{0}^{\infty}\int_{0}^{\infty}\frac{|u(x)-u(y)|^p}{|x-y|^{2+\al+\be}}x^{\al}y^{\be}\,dy\,dx\le \mathcal{F}_{p}^{\al,\be}\int_{0}^{\infty}|u'(x)|^px^{p-1}dx.
$$
Moreover, both constants are best possible.
\end{thm}
For $\al=\be=0$ and $p>1$, by expanding the function $(1-t)^{-2}$ into its Maclaurin series, it may be computed that 
$$
\mathcal{F}_p^{0,0}=2\,\int_{0}^{1}\frac{\left(\log\frac{1}{t}\right)^p}{(1-t)^2}\,dt=2\Gamma(p+1)\zeta(p).
$$
Therefore, denoting $\mathcal{D}_{1,s,p}=\mathcal{D}_{1,s,p}^{0,0}$, as a corollary we obtain the following unweighted inequalities. In particular, it resolves the question concerning the optimal constant in \eqref{ineq. Kufner Persson Samko}.
\begin{cor}
Let $p\ge 1$, $0<s<1$. Then, for all $u\in C_c^1((0,\infty))$,
\begin{align*}
\int_{0}^{\infty}\int_{0}^{\infty}\frac{|u(x)-u(y)|^p}{|x-y|^{1+sp}}\,dy\,dx&\le\left(\frac{p}{|sp-1|}\right)^p\mathcal{D}_{1,s,p}\int_{0}^{\infty}|u'(x)|^px^{p(1-s)}\,dx,\quad sp\ne1,\\
\int_{0}^{\infty}\int_{0}^{\infty}\frac{|u(x)-u(y)|^p}{|x-y|^{2}}\,dy\,dx&\le 2\,\Gamma(p+1)\zeta(p)\int_{0}^{\infty}|u'(x)|^px^{p-1}\,dx,\quad p>1.
\end{align*}
Both constants are sharp.
\end{cor}
For $p=1$ and $\al=\be=0$, since $(t^{s-1}-1)(1-t)^{-s-1}=\frac{1}{s}\frac{d}{dt}\left((t^s-1)(1-t)^{-s}\right)$, we have $\mathcal{D}_{1,s,1}=\frac{2}{s}$. Hence, the sharp constant in the first inequality above equals $\tfrac{2}{s(1-s)}$ and agrees with the one in \eqref{Csp}.

It is well known that the Hardy inequality \eqref{classical weighted Hardy} can be improved. One way to do this is to add extra terms to the right-hand side, the so-called remainder terms, see, e.g. \cite[Theorem 1.3]{MR4372902}. Other types of improvements are also possible. For example, Frank, Laptev and Weidl \cite[Theorem 1]{MR4533300} obtained the following inequality: for $p>1$
\begin{align*}
\int_{0}^{\infty}|u'(x)|^p\,dx&\ge\left(\frac{p-1}{p}\right)^p\int_{0}^{\infty}\max\left\{\sup_{0<y\le x}\frac{|u(y)|^p}{x^p},\sup_{x\le y<\infty}\frac{|u(y)|^p}{y^p}\right\}\,dx\\
&\ge\left(\frac{p-1}{p}\right)^p\int_{0}^{\infty}\frac{|u(x)|^p}{x^p}\,dx.
\end{align*}

Our improvement is of a similar nature. Taking into account the fractional Hardy inequality \eqref{weighted fractional Hardy one dimension}, we obtain the following corollary. 

\begin{cor}\label{cor: improvements of the Hardy inequality}
Under the same assumptions as in Theorem  \ref{thm1} and \eqref{weighted fractional Hardy one dimension}, for $sp\ne\al+\be+1$ we have 
\begin{align*}
\int_{0}^{\infty}|u'(x)|^p x^{p(1-s)+\al+\be}\,dx&\ge\left(\frac{|sp-\al-\be-1|}{p}\right)^p\left(\mathcal{D}_{1,s,p}^{\al,\be}\right)^{-1} \\
&\quad\times\int_{0}^{\infty}\int_{0}^{\infty}\frac{|u(x)-u(y)|^p}{|x-y|^{1+sp}}x^{\al}y^{\be}\,dy\,dx\\
&\ge \left(\frac{|sp-\al-\be-1|}{p}\right)^p\int_{0}^{\infty}\frac{|u(x)|^p}{x^{sp-\al-\be}}\,dx.
\end{align*}
In particular, taking $\al=\be=-\tfrac{p(1-s)}{2}$, for $p>1$ and $\max\left\{0,1-\frac{2}{p}\right\}<s<1$ we obtain
\begin{align*}
\int_{0}^{\infty}|u'(x)|^p\,dx&\ge\left(\frac{p-1}{p}\right)^p\frac{1}{\mathcal{D}_{s,p}}\int_{0}^{\infty}\int_{0}^{\infty}\frac{|u(x)-u(y)|^p}{|x-y|^{1+sp}}\left(xy\right)^{-\frac{p(1-s)}{2}}dy\,dx\\
&\ge\left(\frac{p-1}{p}\right)^p\int_{0}^{\infty}\frac{|u(x)|^p}{x^p}\,dx,    
\end{align*}
where
$$
\mathcal{D}_{s,p}=\mathcal{D}_{1,s,p}^{-p(1-s)/2, -p(1-s)/2}=2\int_{0}^{1}\frac{t^{-\frac{p(1-s)}{2}}\left(1-t^{\frac{p-1}{p}}\right)^p}{(1-t)^{1+sp}}\,dt.
$$
\end{cor}
The above inequalities improve the classical one-dimensional Hardy inequalities \eqref{classical Hardy} and \eqref{classical weighted Hardy} by inserting an intermediate term.
\subsection{Higher order Hardy inequalities and fractional Sobolev spaces}
Let $n\in\mathbb{N}$. An iteration of the weighted Hardy inequality \eqref{classical weighted Hardy} gives the following sharp Hardy--Rellich--Birman inequality for $u\in C_c^n((0,\infty))$
\begin{equation}\label{hardy-rellich-birman}
\int_{0}^{\infty}|u^{(n)}(x)|^px^{\ga}\,dx\ge C_{n,p,\ga}\int_{0}^{\infty}\frac{|u(x)|^p}{x^{np-\ga}}\,dx,    
\end{equation}
where 
$$
C_{n,p,\ga}=\left|\frac{(p-1-\ga)(2p-1-\ga)\cdots(np-1-\ga)}{p^n}\right|^p=\left|\left(\frac{p-1-\ga}{p}\right)_n\right|^p.
$$
Here $(a)_n=a(a+1)\cdots (a+n-1)$.

We will now briefly describe the basic concepts of higher order fractional Sobolev spaces. For a given function $f$, we define its $n$-th order symmetric difference as
$$
\Delta_y^nf(x)=\sum_{k=0}^n(-1)^{n-k}{n\choose k}f\left(\frac{k}{n}x+\frac{n-k}{n}y\right).
$$
In particular,
\begin{align*}
\Delta_y^1f(x)&=f(x)-f(y),\\
\Delta_y^2f(x)&=f(x)-2f\left(\tfrac{x+y}{2}\right)+f(y),\\
\Delta_y^3f(x)&=f(x)-3f\left(\tfrac{2x+y}{3}\right)+3f\left(\tfrac{x+2y}{3}\right)-f(y)
\end{align*}
and so on.

We now define a higher order weighted Gagliardo seminorm
$$
[f]^p_{W^{s,p}_{n,\al,\be}}=\int_{0}^{\infty}\int_{0}^{\infty}\frac{\left|\Delta_y^nf(x)\right|^p}{|x-y|^{1+nsp}}x^{\al}y^{\be}\,dy\,dx.
$$
For $f\in C_c^{n}((0,\infty))$, from Taylor's formula it follows that there exists a constant $C>0$ such that 
$$
\left|\Delta_y^nf(x)\right|\le C\min\left\{1,|x-y|^n\right\}.
$$
Using the above property together with the compactness of the support, it may be shown that for such a function, $[f]^p_{W^{s,p}_{n,\al,\be}}$ is finite if $\al,\be\in (-1,nsp)$.

In the unweighted case, such expressions have appeared in the literature; see \cite{MR3073453, MR2321727, MR3986928, MR5040089}. In particular, Borghol \cite{MR2321727} established a connection between higher order Gagliardo seminorms and the classical Sobolev norm via a version of the Bourgain--Brezis--Mironescu formula for $p>1$:
$$
\lim_{s\rightarrow 1^{-}}(1-s)\int_{0}^{\infty}\int_{0}^{\infty}\frac{\left|\Delta_y^nf(x)\right|^p}{|x-y|^{1+nsp}}\,dy\,dx=\frac{2}{pn^{np+1}} \int_{0}^{\infty}\left|f^{(n)}(x)\right|^pdx,\quad f\in W^{n,p}((0,\infty)). 
$$

Our second main result is the analogue of Theorem \ref{thm1} for higher order symmetric difference operators. To formulate it, we first need to define some quantities. Fix $p,n\ge 1$, $0<t<1$. For $\ga\ne mp-1$, $m\in\{1,2,\ldots,n\}$, we put
$$
\varphi_\ga(t)=\sum_{k=0}^{n}(-1)^{n-k}{n\choose k}\left(t+\tfrac{k}{n}(1-t)\right)^{\frac{np-\ga-1}{p}},
$$
and for $\ga=mp-1$ for some $m\in\{1,2,\ldots,n\}$, 
$$
\psi_\ga(t)=\sum_{k=0}^{n}(-1)^{n-k}{n\choose k}\left(t+\tfrac{k}{n}(1-t)\right)^{n-m}\log\left(t+\tfrac{k}{n}(1-t)\right).
$$
Furthermore, we define the constants
\begin{align*}
\mathcal{A}^{\al,\be}_{s,p,n}&=\int_{0}^{1}\frac{\left(t^{\al}+t^{\be}\right)\left|\varphi_{\ga}(t)\right|^p}{(1-t)^{1+nsp}}\,dt,\quad \ga=np(1-s)+\al+\be\ne mp-1,\\
\mathcal{B}^{\al,\be}_{p,n,m}&=\int_{0}^{1}\frac{\left(t^{\al}+t^{\be}\right)\left|\psi_{mp-1}(t)\right|^p}{(1-t)^{(n-m)p+2+\al+\be}}\,dt,\quad m\in\{1,2,\ldots,n\}.
\end{align*}
It may be checked that $\mathcal{A}^{\al,\be}_{s,p,n}<\infty$ if and only if $\al,\be\in(-1,nsp)$, while $\mathcal{B}^{\al,\be}_{p,n,m}<\infty$ if and only if $\al,\be>-1$, $\al+\be<mp-1$.
\begin{thm}\label{thm: higher order inequalities}

Let $p,n\ge 1$, $0<s<1$, $\al,\be\in (-1,nsp)$. Let $u\in C_c^{n}((0,\infty))$. Then
\\
(i) if $np(1-s)+\al+\be\ne mp-1$ for all $m\in\{1,2,\ldots,n\}$, 
\begin{align}\label{higher order inequality 1}
\nonumber\int_{0}^{\infty}\int_{0}^{\infty}\frac{\left|\Delta_y^nu(x)\right|^p}{|x-y|^{1+nsp}}x^{\al}y^{\be}\,dy\,dx&\le \left|\left(\frac{p-1-np(1-s)-\al-\be}{p}\right)_n\right|^{-p}\mathcal{A}^{\al,\be}_{s,p,n}\\
&\quad\times\int_{0}^{\infty}\left|u^{(n)}(x)\right|^px^{np(1-s)+\al+\be}\,dx,
\end{align}
\\
(ii) if $np(1-s)+\al+\be=mp-1$ for some $m\in\{1,2,\ldots,n\}$, 
\begin{equation}\label{higher order inequality 2}
\int_{0}^{\infty}\int_{0}^{\infty}\frac{\left|\Delta_y^nu(x)\right|^p}{|x-y|^{(n-m)p+2+\al+\be}}x^{\al}y^{\be}\,dy\,dx\le\frac{\mathcal{B}^{\al,\be}_{p,n,m}}{\left((m-1)!(n-m)!\right)^p}\int_{0}^{\infty}\left|u^{(n)}(x)\right|^px^{mp-1}\,dx.
\end{equation}
Both inequalities are sharp.
\end{thm}
For example, for $n=2$ and $\al=\be=0$, we have the following sharp inequalities
\begin{align*}
\int_{0}^{\infty}\int_{0}^{\infty}\frac{\left|u(x)+u(y)-2u\left(\tfrac{x+y}{2}\right)\right|^p}{|x-y|^{1+2sp}}\,dy\,dx&\le\left(\frac{p^{2}}{\left|(2sp-1)(2sp-p-1)\right|}\right)^p\mathcal{A}_{s,p}\\
&\quad\times\int_{0}^{\infty}\left|u''(x)\right|^px^{2p(1-s)}\,dx,\,sp\ne\tfrac{1}{2},\tfrac{p+1}{2},\\    
\int_{0}^{\infty}\int_{0}^{\infty}\frac{\left|u(x)+u(y)-2u\left(\tfrac{x+y}{2}\right)\right|^p}{|x-y|^{p+2}}\,dy\,dx&\le \mathcal{B}^{1}_{p}\int_{0}^{\infty}\left|u''(x)\right|^px^{p-1}\,dx,\\
\int_{0}^{\infty}\int_{0}^{\infty}\frac{\left|u(x)+u(y)-2u\left(\tfrac{x+y}{2}\right)\right|^p}{|x-y|^{2}}\,dy\,dx&\le \mathcal{B}^{2}_{p}\int_{0}^{\infty}\left|u''(x)\right|^px^{2p-1}\,dx,
\end{align*}
where the constants are given by 
\begin{align*}
\mathcal{A}_{s,p}&=2\int_{0}^{1}\frac{\left|1+t^{\frac{2sp-1}{p}}-2\left(\tfrac{1+t}{2}\right)^{\frac{2sp-1}{p}}\right|^p}{(1-t)^{1+2sp}}\,dt,\\
\mathcal{B}^{1}_{p}&=2\int_{0}^{1}\frac{\left|t\log t-(1+t)\log\left(\tfrac{1+t}{2}\right)\right|^p}{(1-t)^{p+2}}\,dt,\\
\mathcal{B}^{2}_{p}&=2\int_{0}^{1}\frac{\left|\log t-2\log\left(\tfrac{1+t}{2}\right)\right|^p}{(1-t)^{2}}\,dt.
\end{align*}
\begin{rem}
For $p=2$, some constants can be computed explicitly. For example, one has
\begin{align*}
\mathcal{B}^{1}_{2}&=2\int_{0}^{1}\frac{\left(t\log t-(1+t)\log\left(\tfrac{1+t}{2}\right)\right)^2}{(1-t)^{4}}\,dt= \frac{5\pi^2}{72}-\frac{\log 2}{3}-\frac{\log^2 2}{3},\\
\mathcal{B}^{2}_{2}&=2\int_{0}^{1}\frac{\left(\log t-2\log\left(\tfrac{1+t}{2}\right)\right)^2}{(1-t)^{2}}\,dt=\frac{\pi^2}{3}-4\log^2 2.
\end{align*}
In some cases, the constant $\mathcal{B}_{2,n,m}=\mathcal{B}_{2,n,m}^{0,0}$ may be expressed in terms of values of certain special values, like Riemann zeta or polylogarithms. However, these closed-form expressions are not elegant, so we will not focus on them.
\end{rem}
\subsection{Fractional Rellich inequalities and improvements of the classical weighted Rellich inequality}
We are able to prove an analogue of Corollary \ref{cor: improvements of the Hardy inequality} for second order differences, under suitable restrictions on the parameters. To this end, we first prove a~ fractional Rellich-type inequality, stated below. This result is of independent interest. 

\begin{thm}[Fractional Rellich inequality for second order differences]\label{Thm: fractional Rellich}
Let $p\ge 1$, $0<s<1$, and $u\in C_c^2((0,\infty))$. Suppose that the parameters $\al$, $\be$ satisfy $\al,\be\in(-1,2sp)$ and, in addition,
\begin{equation}\label{assumption}
0<\frac{2sp-\al-\be-1}{p}<1.
\end{equation}
Then, the following fractional Rellich inequality holds
\begin{equation}\label{Hardyhalfline}
\int_{0}^{\infty}\int_{0}^{\infty}\frac{\left|u(x)+u(y)-2u\left(\tfrac{x+y}{2}\right)\right|^p}{|x-y|^{1+2sp}}x^{\al}y^{\be}\,dy\,dx\geq\mathcal{A}_{s,p}^{\al,\be}\int_{0}^{\infty}\frac{|u(x)|^p}{x^{2sp-\al-\be}}\,dx,
\end{equation}
where
\begin{equation}\label{sharpA}
\mathcal{A}_{s,p}^{\al,\be}=\int_{0}^{1}\frac{\left(t^{\al}+t^{\be}\right)\left|2\left(\tfrac{1+t}{2}\right)^{\frac{2sp-\al-\be-1}{p}}-1-t^{\frac{2sp-\al-\be-1}{p}}\right|^p}{(1-t)^{1+2sp}}\,dt.    
\end{equation}
Moreover, the constant defined in \eqref{sharpA} is sharp.
\end{thm}
The assumption \eqref{assumption} is crucial in our proof and we do not know whether it can be relaxed. However, we conjecture that \eqref{sharpA} is the sharp constant in the fractional Rellich inequality for a much larger range of parameters.




\begin{cor}
Assuming \eqref{assumption}, we have the following sharp inequalities
\begin{align*}
\int_{0}^{\infty}\left|u''(x)\right|^px^{2p(1-s)+\al+\be}\,dx&\ge\left(\frac{|(2sp-\al-\be-1)(2sp-p-\al-\be-1)|}{p^2}\right)^p\left(\mathcal{A}_{s,p}^{\al,\be}\right)^{-1}\\
&\quad\times\int_{0}^{\infty}\int_{0}^{\infty}\frac{\left|u(x)+u(y)-2u\left(\tfrac{x+y}{2}\right)\right|^p}{|x-y|^{1+2sp}}x^{\al}y^{\be}\,dy\,dx\\
&\ge\left(\frac{|(2sp-\al-\be-1)(2sp-p-\al-\be-1)|}{p^2}\right)^p\int_{0}^{\infty}\frac{|u(x)|^p}{x^{2sp-\al-\be}}dx.
\end{align*}
In particular, if $\al=\be=0$, denoting $\mathcal{A}_{s,p}=\mathcal{A}_{s,p}^{0,0}$, for $\tfrac{1}{2p}<s<\tfrac{1}{2}+\tfrac{1}{2p}$ it holds
\begin{align*}
   \int_{0}^{\infty}\left|u''(x)\right|^px^{2p(1-s)}\,dx&\ge\left(\frac{|(2sp-1)(2sp-p-1)|}{p^2}\right)^p\left(\mathcal{A}_{s,p}\right)^{-1}\\
&\quad\times\int_{0}^{\infty}\int_{0}^{\infty}\frac{\left|u(x)+u(y)-2u\left(\tfrac{x+y}{2}\right)\right|^p}{|x-y|^{1+2sp}}\,dy\,dx\\
&\ge\left(\frac{|(2sp-1)(2sp-p-1)|}{p^2}\right)^p\int_{0}^{\infty}\frac{|u(x)|^p}{x^{2sp}}\,dx. 
\end{align*}
\end{cor}
Unfortunately, we are not able to prove the same result under less restrictive assumptions on the parameters, nor for higher order symmetric difference operators. This would require a sharp fractional Hardy
inequality for differences of order $n\ge 3$. Our proof of Theorem \ref{Thm: fractional Rellich} is  based on the reverse triangle inequality in a weighted $L^p$ space and does not directly generalise to higher order symmetric differences.
\subsection{Higher dimensions and Hardy inequalities in a half-space} 
Let
$$
\Rplus=\{x=(x',x_d)\in\R^{d-1}\times\R\colon x_d>0\}
$$
be the half-space in $\R^d$, $d\ge 2$. A version of the Hardy inequality \eqref{classical weighted Hardy} for the half-space reads as follows
\begin{equation}\label{classical weighted Hardy half-space}
\int_{\Rplus}|\nabla u(x)|^p x_d^{\ga}\,dx\ge\left(\frac{|p-1-\ga|}{p}\right)^p\int_{\Rplus}|u(x)|^px_d^{\ga-p}\,dx,    
\end{equation}
for all $u\in C_c^1\left(\Rplus\right)$. On the other hand, the fractional version of the Hardy inequality on the half-space is 
\begin{equation}\label{fractional Hardy halfspace}
\int_{\Rplus}\int_{\Rplus}\frac{|u(x)-u(y)|^p}{|x-y|^{d+sp}}x_d^{\al}y_d^{\be}\,dy\,dx\ge\mathcal{D}_{d,s,p}^{\al,\be}\int_{\Rplus}\frac{|u(x)|^p}{x_d^{sp-\al-\be}}dx,
\end{equation}
where $\al,\be\in(-1,sp)$, $0<s<1$, $p\ge 1$, $u\in C_c^1\left(\Rplus\right)$, and
$$
\mathcal{D}_{d,s,p}^{\al,\be}=\pi^{\frac{d-1}{2}}\frac{\Gamma\left(\frac{1+sp}{2}\right)}{\Gamma\left(\frac{d+sp}{2}\right)}\mathcal{D}_{1,s,p}^{\al,\be}.
$$
See \cite{MR2663757,MR2723817, MR4705882} for proofs and details.

Our next result is an analogue of Theorem \ref{thm1} for the half-space. To formulate it, let us first define a weighted Gagliardo-type functional
\begin{equation}\label{Functional I}
I_{s,p}^{\al,\be}(u)=\int_{\Rplus}\int_{\Rplus}\frac{|u(x)-u(y)|^p}{|x-y|^{d+p}}|x_d-y_d|^{p(1-s)}x_d^{\al}y_d^{\be}\,dy\,dx.
\end{equation}
Moreover, let 
$$
\kappa_{d,p}=\frac{\Gamma\left(\frac{d+p}{2}\right)}{\pi^{\frac{d-1}{2}}\Gamma\left(\frac{1+p}{2}\right)}.
$$
\begin{thm}\label{thm: hardy on halfspace}
Let $0<s<1$, $p\ge 1$, $d\ge 2$, $\al,\be\in(-1,sp)$. Let $u\in C_c^1\left(\Rplus\right)$.  Then, for $sp\ne\al+\be+1$,
\begin{align}\label{halfspace inequality 1}
\nonumber\int_{\Rplus}|\nabla u(x)|^p x_d^{p(1-s)+\al+\be}\,dx&\ge\left(\frac{|sp-\al-\be-1|}{p}\right)^p\frac{\kappa_{d,p}}{\mathcal{D}_{1,s,p}^{\al,\be}}I_{s,p}^{\al,\be}(u)\\
&\ge \left(\frac{|sp-\al-\be-1|}{p}\right)^p\int_{\Rplus}\frac{|u(x)|^p}{x_d^{sp-\al-\be}}\,dx.
\end{align}
For $sp=\al+\be+1$, 
\begin{equation}\label{halfspace inequality 2}
I_{s,p}^{\al,\be}(u)\le\frac{\mathcal{F}_p^{\al,\be}}{\kappa_{d,p}}\int_{\Rplus}|\nabla u(x)|^p x_d^{p-1}\,dx.
\end{equation}
All the constants appearing above are sharp.
\end{thm}
The functional defined in \eqref{Functional I} differs from the standard weighted Gagliardo seminorm
$$
\left(\int_{\Rplus}\int_{\Rplus}\frac{|u(x)-u(y)|^p}{|x-y|^{d+sp}}x_d^{\al}y_d^{\be}\,dy\,dx\right)^{\frac{1}{p}}.
$$
Clearly,
$$
I_{s,p}^{\al,\be}(u)\le \int_{\Rplus}\int_{\Rplus}\frac{|u(x)-u(y)|^p}{|x-y|^{d+sp}}x_d^{\al}y_d^{\be}\,dy\,dx.
$$
However, we are able to prove a converse result: there exists a constant $C^{\al,\be}_{s,p,d}\in(0,1)$ such that
$$
I_{s,p}^{\al,\be}(u)\ge C^{\al,\be}_{s,p,d}\int_{\Rplus}\int_{\Rplus}\frac{|u(x)-u(y)|^p}{|x-y|^{d+sp}}x_d^{\al}y_d^{\be}\,dy\,dx,
$$
for all measurable functions $u$, see Theorem \ref{Lemma: comparability} in the Appendix. Using this comparability, we obtain another inequality, being a direct generalisation of the one-dimensional inequality established in Theorem \ref{thm1}, but with a non-optimal constant.
\begin{thm}\label{thm: reverse Hardy on half-space}
Let $0<s<1$, $p\ge 1$, $d\ge 2$, $\al,\be\in(-1,sp)$. Then, there exists a constant $K_{s,p,d}^{\al,\be}>0$ such that for all $u\in C_c^1\left(\Rplus\right)$
\begin{equation}\label{reverse Hardy halfspace}
 \int_{\Rplus}|\nabla u(x)|^p x_d^{p(1-s)+\al+\be}\,dx\ge K^{\al,\be}_{s,p,d}\int_{\Rplus}\int_{\Rplus}\frac{|u(x)-u(y)|^p}{|x-y|^{d+sp}}x_d^{\al}y_d^{\be}\,dy\,dx.
\end{equation}
Moreover, for $s>1-\tfrac{1}{p}$, the constant in \eqref{reverse Hardy halfspace} can be taken explicitly as 
\begin{align*}
K_{s,p,d}^{\al,\be}&=\frac{\Ga\left(\frac{d-p(1-s)}{2}\right)}{\pi^{\frac{d-1}{2}}\Ga\left(\frac{1-p(1-s)}{2}\right)}\left(\frac{|sp-\al-\be-1|}{p}\right)^p\left(\mathcal{D}_{1,s,p}^{\al,\be}\right)^{-1},\,\,\,sp\ne\al+\be+1,\\
K_{s,p,d}^{\al,\be}&=\frac{\Ga\left(\frac{d+\al+\be-p+1}{2}\right)}{\pi^{\frac{d-1}{2}}\Ga\left(\frac{\al+\be-p+2}{2}\right)}\left(\mathcal{F}_{p}^{\al,\be}\right)^{-1},\,\,\,sp=\al+\be+1.
\end{align*}
In the case $p=2$ and $\tfrac{1}{2}<s<1$, one may even increase its value and take
\begin{align*}
K_{s,2,d}^{\al,\be}&=(2s-1)\left(\frac{|2s-\al-\be-1|}{2}\right)^2\left(\mathcal{D}_{d,s,2}^{\al,\be}\right)^{-1},\quad 2s\ne\al+\be+1,\\
K_{s,2,d}^{\al,\be}&=\frac{2\,\Ga\left(\frac{d+\al+\be+1}{2}\right)}{\pi^{\frac{d-1}{2}}\Ga\left(\frac{\al+\be}{2}\right)}\left(\mathcal{F}_{2}^{\al,\be}\right)^{-1},\quad 2s=\al+\be+1.
\end{align*}
\end{thm}
Similar inequalities on cubes were recently studied in \cite{MR5014073}.
We have not been able to establish a sharp form of the constant appearing in \eqref{reverse Hardy halfspace}. However, considering Hardy inequalities \eqref{classical weighted Hardy half-space} and \eqref{fractional Hardy halfspace}, for $sp\ne\al+\be+1$ it must hold
\begin{equation}\label{bound for K}
K^{\al,\be}_{s,p,d}\le \left(\frac{|sp-\al-\be-1|}{p}\right)^p\left(\mathcal{D}_{d,s,p}^{\al,\be}\right)^{-1}.  
\end{equation}
We conjecture that \eqref{bound for K} is in fact an equality, at least in some cases, however, this problem seems to be much more complicated and requires very likely different techniques than used in this paper. Also, let us notice that for $p=2$ and $s>\frac{1}{2}$, $2s\ne\al+\be+1$, the sharp constant $C$ in \eqref{reverse Hardy halfspace} must satisfy
$$
(2s-1)\left(\frac{|2s-\al-\be-1|}{2}\right)^2\left(\mathcal{D}_{d,s,2}^{\al,\be}\right)^{-1}\le C\le \left(\frac{|2s-\al-\be-1|}{2}\right)^2\left(\mathcal{D}_{d,s,2}^{\al,\be}\right)^{-1}.
$$

The paper is organised as follows. In Section \ref{Section2} we prove the one-dimensional Hardy inequalities mentioned in the introduction, most importantly, Theorem \ref{thm1}, by establishing first some auxiliary lemmas. We then generalise them in Section \ref{Section3} to higher order symmetric differences. Section \ref{Section4} contains proofs of results concerning the half-space. Finally, in the Appendix, we give a proof of the comparability between the functional defined in \eqref{Functional I} and the weighted Gagliardo seminorm.
\section{One-dimensional Hardy inequalities}\label{Section2}
We need the following well-known fact, which is essentially a reformulation of the weighted $L^p$ boundedness of the Hardy--Steklov operator 
$$
\mathcal{H}_{a}^bu(x)=\frac{1}{(b-a)x}\int_{ax}^{bx}u(t)\,dt,\quad 0<a<b.
$$
\begin{prop}\label{prop1}
Let $0<a<b$, $p\ge 1$, $\ga\in\R$. Then, for a locally absolutely continuous function $u$,\\
\\
(i) if $\ga\neq p-1$, 
$$
\int_{0}^{\infty}|u'(x)|^px^{\ga}\,dx\ge\left(\frac{|p-1-\ga|}{p}\right)^p\left|b^{\frac{p-1-\ga}{p}}-a^{\frac{p-1-\ga}{p}}\right|^{-p}\int_{0}^{\infty}\frac{|u(bx)-u(ax)|^p}{x^{p-\ga}}\,dx;
$$
\\
\\
(ii)\,if $\ga=p-1$, 
$$
\int_{0}^{\infty}|u'(x)|^px^{p-1}\,dx\ge\frac{1}{\left(\log\tfrac{b}{a}\right)^p}\int_{0}^{\infty}\frac{|u(bx)-u(ax)|^p}{x}\,dx.
$$
\end{prop}
\begin{proof}
 By Minkowski's integral inequality,
 \begin{align*}
\left(\int_{0}^{\infty}\frac{|u(bx)-u(ax)|^p}{x^{p-\ga}}\,dx\right)^{\frac{1}{p}}&=\left(\int_{0}^{\infty}\frac{1}{x^{p-\ga}}\left|\int_{ax}^{bx}u'(t)\,dt\right|^pdx\right)^{\frac{1}{p}}\\
&=\left(\int_{0}^{\infty}x^{\ga}\left|\int_a^b u'(tx)\,dt\right|^pdx\right)^{\frac{1}{p}}\\
&\le\int_a^b\left(\int_{0}^{\infty}|u'(tx)|^p x^{\ga}\,dx\right)^{\frac{1}{p}}dt\\
&=\left(\int_a^bt^{-\frac{\ga+1}{p}}\,dt\right) \left(\int_{0}^{\infty}|u'(x)|^p x^{\ga}\,dx\right)^{\frac{1}{p}}
 \end{align*}
 and the result follows by calculating $\int_a^bt^{-\frac{\ga+1}{p}}\,dt$.
\end{proof}

\begin{proof}[Proof of Theorem \ref{thm1}]
By symmetrisation and the substitution $y\mapsto xy$, we have
\begin{align*}
\int_{0}^{\infty}\int_{0}^{\infty}\frac{|u(x)-u(y)|^p}{|x-y|^{1+sp}}x^{\al}y^{\be}\,dy\,dx&=\frac{1}{2}\int_{0}^{\infty}\int_{0}^{\infty}\frac{|u(x)-u(y)|^p}{|x-y|^{1+sp}}\left(x^{\al}y^{\be}+x^{\be}y^{\al}\right)\,dy\,dx\\
&=\int_{0}^{\infty}\int_{0}^{x}\frac{|u(x)-u(y)|^p}{|x-y|^{1+sp}}\left(x^{\al}y^{\be}+x^{\be}y^{\al}\right)\,dy\,dx\\
&=\int_{0}^{1}\frac{y^{\al}+y^{\be}}{(1-y)^{1+sp}}\,dy\int_{0}^{\infty}|u(x)-u(xy)|^px^{-sp+\al+\be}\,dx.
\end{align*}
By Proposition \ref{prop1}, if $sp\ne 1+\al+\be$,
\begin{align*}
&\int_{0}^{\infty}|u(x)-u(xy)|^px^{-sp+\al+\be}\,dx\\
&\le\left(\frac{p}{|sp-\al-\be-1|}\right)^p\left|1-y^{(sp-\al-\be-1)/p}\right|^p\int_{0}^{\infty}|u'(x)|^p x^{p(1-s)+\al+\be}\,dx
\end{align*}
and, if $sp=\al+\be+1$, then 
\begin{align*}
&\int_{0}^{\infty}\frac{|u(x)-u(xy)|^p}{x}\,dx\le\left(\log\frac{1}{y}\right)^p \int_{0}^{\infty}|u'(x)|^p x^{p-1}\,dx. 
\end{align*}
Hence, after rearranging, we obtain the statement of the theorem. To justify the sharpness of the constants, let us first assume that $sp\ne \al+\be +1$. Let $\Lambda$ be the sharp constant in the inequality
$$
\int_{0}^{\infty}|u'(x)|^px^{p(1-s)+\al+\be}\,dx\ge \Lambda\int_{0}^{\infty}\int_{0}^{\infty}\frac{|u(x)-u(y)|^p}{|x-y|^{1+sp}}x^{\al}y^{\be}\,dy\,dx.
$$
We have shown that
$$\Lambda\ge\left(\frac{|sp-\al-\be-1|}{p}\right)^p\left(\mathcal{D}_{1,s,p}^{\al,\be}\right)^{-1}.$$ 
Moreover, by the weighted fractional Hardy inequality \eqref{weighted fractional Hardy one dimension}, 
\begin{align*}
\int_{0}^{\infty}|u'(x)|^p x^{p(1-s)+\al+\be}\,dx&\ge \Lambda\int_{0}^{\infty}\int_{0}^{\infty}\frac{|u(x)-u(y)|^p}{|x-y|^{1+sp}}x^{\al}y^{\be}\,dy\,dx\\
&\ge \Lambda\mathcal{D}_{1,s,p}^{\al,\be}\int_{0}^{\infty}\frac{|u(x)|^p}{x^{sp-\al-\be}}\,dx,
\end{align*}
hence, it must hold 
$$
\Lambda\le\left(\frac{|sp-\al-\be-1|}{p}\right)^p\left(\mathcal{D}_{1,s,p}^{\al,\be}\right)^{-1},
$$
by the sharpness of \eqref{classical weighted Hardy}, which in this case reads
$$
\int_{0}^{\infty}|u'(x)|^px^{p(1-s)+\al+\be}\,dx\ge\left(\frac{|sp-\al-\be-1|}{p}\right)^p \int_{0}^{\infty}\frac{|u(x)|^p}{x^{sp-\al-\be}}\,dx.
$$
Therefore, $\Lambda=\left(\frac{|sp-\al-\be-1|}{p}\right)^p\left(\mathcal{D}_{1,s,p}^{\al,\be}\right)^{-1}$.

Suppose now that $sp=\al+\be+1$. For $0<\ve<N$, we define
$$
u_{\ve,N}(x)=\begin{cases}\log\frac{N}{\ve},&\text{ if }0<x<\ve,\\
\log\frac{N}{x},&\text{ if }\ve\le x<N,\\
0,&\text{ if }x\ge N.
\end{cases}
$$
Then, we have 
$$
\int_{0}^{\infty}|u_{\ve,N}'(x)|^px^{p-1}\,dx=\int_{\ve}^N\frac{dx}{x}=\log\frac{N}{\ve}
$$
and, for fixed $0<\de<N-\ve$,
\begin{align*}
\int_{0}^{\infty}\int_{0}^{\infty}\frac{|u_{\ve,N}(x)-u_{\ve,N}(y)|^p}{|x-y|^{2+\al+\be}}x^{\al}y^{\be}\,dy\,dx&\ge\int_{\ve}^{N}\int_{\ve}^{N}\frac{\left|\log\frac{N}{x}-\log\frac{N}{y}\right|^p}{|x-y|^{2+\al+\be}}x^{\al}y^{\be}\,dy\,dx&\\
&=\int_{\ve}^{N}\int_{\ve}^{x}\frac{|\log x-\log y|^p}{|x-y|^{2+\al+\be}}\left(x^{\al}y^{\be}+x^{\be}y^{\al}\right)\,dy\,dx\\
&=\int_{\ve}^{N}\frac{dx}{x}\int_{\frac{\ve}{x}}^{1}\frac{\left(\log \frac{1}{y}\right)^p}{(1-y)^{2+\al+\be}}\left(y^{\al}+y^{\be}\right)\,dy\\
&\ge\int_{\ve+\de}^{N}\frac{dx}{x}\int_{\frac{\ve}{\ve+\de}}^{1}\frac{\left(\log \frac{1}{y}\right)^p}{(1-y)^{2+\al+\be}}\left(y^{\al}+y^{\be}\right)\,dy\\
&=\log\frac{N}{\ve+\de}\int_{\frac{\ve}{\ve+\de}}^{1}\frac{\left(y^{\al}+y^{\be}\right)\left(\log \frac{1}{y}\right)^p}{(1-y)^{2+\al+\be}}\,dy.
\end{align*}
Consequently,
\begin{align*}
\frac{\displaystyle\int_{0}^{\infty}|u_{\ve,N}'(x)|^px^{p-1}\,dx}{\displaystyle\int_{0}^{\infty}\int_{0}^{\infty}\frac{|u_{\ve,N}(x)-u_{\ve,N}(y)|^p}{|x-y|^{2+\al+\be}}x^{\al}y^{\be}\,dy\,dx}&\le\frac{\log N-\log\ve}{\left(\log N-\log(\ve+\de)\right)\displaystyle\int_{\frac{\ve}{\ve+\de}}^{1}\frac{\left(y^{\al}+y^{\be}\right)\left(\log \frac{1}{y}\right)^p}{(1-y)^{2+\al+\be}}\,dy}.
\end{align*}
Letting now $N\rightarrow\infty$ and then $\ve\rightarrow 0^+$, we obtain that the ratio on the right-hand side above tends to $\frac{1}{\mathcal{F}_{p}^{\al,\be}}$. The proof is complete.
\end{proof}
\begin{rem}\label{justification}
Let $\al=\be=0$. We will show that the constant $C_{s,p}$ from \eqref{Csp} is not sharp, unless $p=1$. To this end, we need to check that for $p>1$
\begin{align*}
\left(\frac{p}{|sp-1|}\right)^p\mathcal{D}_{1,s,p}&<\frac{2}{p s^{p}(1-s)},\quad sp\ne1,\\
\Gamma(p+1)\ze(p)&<\frac{p^p}{p-1},\quad p>1,
\end{align*}
because it could happen that these quantities are equal for some $s$ and $p$. To prove this claim, denote $\te=\tfrac{sp-1}{p}$. If $C_*=\left(\frac{p}{|sp-1|}\right)^p\mathcal{D}_{1,s,p}$ or $C_*=2\Gamma(p+1)\ze(p)$, in both cases we have by the substitution $t=\tfrac{1}{1+y}$ and application of the Hardy inequality \eqref{classical weighted Hardy}
\begin{align*}
C_*&=2\int_{0}^{\infty}\left(\int_{0}^{y}(1+z)^{\te-1}\,dz\right)^{p}y^{-1-sp}\,dy\\
&<\frac{2}{s^p}\int_{0}^{\infty}y^{p-1-sp}(1+y)^{p(\te-1)}\,dy=\frac{2}{s^p}\B(p(1-s),1)\\
&=\frac{2}{s^p}\frac{1}{p(1-s)}.
\end{align*}
We used here the fact that for $p>1$, the Hardy inequality is strict for every function that does not vanish identically. That proves our claim.
\end{rem}
\section{Higher order one-dimensional Hardy inequalities}\label{Section3}
We will need a generalised version of Proposition \ref{prop1} for higher order differences. To this end, for $0<a<b$, $n\ge 1$ and a function $u\in C^n((0,\infty))$, we put $\de=\frac{b-a}{n}$ and define
$$
h_n(x)=\sum_{k=0}^n(-1)^{n-k}{n\choose k}u\left(\left(a+k\de\right)x\right).
$$
We also define the open set
$$
\Om_n=\left\{a<t_1<a+\de,t_1<t_2<t_1+\de,\dots,t_{n-1}<t_n<t_{n-1}+\de\right\}\subset\R^n.
$$
\begin{lem}\label{Lemma hn(x)}
It holds
\begin{equation}\label{hn}
h_n(x)=x^n\int_{\Om_n}u^{(n)}\left(xt_n\right)\,dt_1\,dt_2\ldots dt_n.
\end{equation}
\end{lem}
\begin{proof}
We first notice that \eqref{hn} is equivalent to
\begin{equation}\label{hn2}
h_n(x)=\int_{ax}^{ax+\de x}dt_1\int_{t_1}^{t_1+\de x}dt_2\ldots\int_{t_{n-1}}^{t_{n-1}+\de x}u^{(n)}(t_n)\,dt_n,
\end{equation}
by a chain of substitutions $t_1\mapsto t_1 x,\dots, t_n\mapsto t_n x$. Let $d=\de x$, $\Delta_dg(t)=g(t+d)-g(t)$. By definition, we have $h_n(x)=\Delta^n_d u(ax)$. We claim that for all $d>0$, $t>0$ and all $g\in C^n((0,\infty))$
$$
\Delta_d^n g(t)=\int_{t}^{t+d}dt_1\int_{t_1}^{t_1+d}dt_2\ldots\int_{t_{n-1}}^{t_{n-1}+d}g^{(n)}(t_n)\,dt_n
$$
 We then proceed by induction: for $n=1$, this is just the Newton--Leibniz formula. To justify the induction step, it suffices to see that
$$
\Delta_d^{n+1}g(t)=\left(\Delta^n_d g\right)(t+d)-\left(\Delta^n_d g\right)(t)=\int_{t}^{t+d}\Delta_d^ng'(s)\,ds
$$
and apply the induction hypothesis to $g'$. That ends the proof.
\end{proof}
We will also need the following technical lemma. 
\begin{lem}\label{integral over Omega n}
Let $0<a<b$, $\de=\tfrac{b-a}{n}$, $n\ge 1$, $\ga\in\R$. Then
\\
(i) for $\ga\notin\{-1,-2,\dots,-n\}$
$$
\int_{\Om_n}t_n^{\ga}\,dt_1\,dt_2\ldots dt_n=\frac{1}{(\ga+1)_n}\sum_{k=0}^{n}(-1)^{n-k} {n\choose k}\left(a+k\de\right)^{\ga+n},
$$    
\\
(ii) for $\ga=-m$, $m\in\{1,2,\dots, n\}$,
\begin{align*}
\int_{\Om_n}t_n^{-m}\,dt_1\,dt_2\ldots dt_n=\frac{(-1)^{m-1}}{(m-1)!(n-m)!}\sum_{k=0}^{n}(-1)^{n-k}{n\choose k}\left(a+k\de\right)^{n-m}\log\left(a+k\de\right).
\end{align*}
\end{lem}
\begin{proof}
Let $u(t)=\frac{t^{\ga+n}}{(\ga+1)_n}$ in case (i) and $u(t)=\frac{(-1)^{m-1}}{(m-1)!(n-m)!}t^{n-m}\log t$ in case (ii). In both cases we have $u^{(n)}(t)=t^{\ga}$, so we can apply Lemma \ref{Lemma hn(x)} with $x=1$.
\end{proof}
Now, we are in a position to prove a generalised version of Proposition \ref{prop1}.
\begin{prop}\label{generalised proposition}
Let $0<a<b$, $p,n\ge 1$, $\de=\tfrac{b-a}{n}$, $u\in C_c^n((0,\infty))$. Then\\
\\
(i) for $\ga\notin\{p-1,2p-1,\ldots,np-1\},$
\begin{align*}
\int_{0}^{\infty}\left|u^{(n)}(x)\right|^px^{\ga}\,dx\ge\left|\left(\frac{p-\ga-1}{p}\right)_n\right|^p\left|\sum_{k=0}^{n}(-1)^{n-k} {n\choose k}\left(a+k\de\right)^{\frac{np-\ga-1}{p}}\right|^{-p}\int_{0}^{\infty}\frac{|h_n(x)|^p}{x^{np-\ga}}dx,    
\end{align*}
\\
(ii) for $\ga=mp-1$, $m\in\{1,2,\dots,n\}$,
\begin{align*}
 \int_{0}^{\infty}&\left|u^{(n)}(x)\right|^px^{mp-1}\,dx\\
 &\ge\left((m-1)!(n-m)!\right)^p\left|\sum_{k=0}^{n}(-1)^{n-k}{n\choose k}\left(a+k\de\right)^{n-m}\log\left(a+k\de\right)\right|^{-p}\int_{0}^{\infty}\frac{|h_n(x)|^p}{x^{(n-m)p+1}}dx.
\end{align*}
\end{prop}
\begin{proof}
By Lemma \ref{Lemma hn(x)} and Minkowski's integral inequality, we have 
\begin{align*}
\left(\int_{0}^{\infty}\frac{|h_n(x)|^p}{x^{np-\ga}}dx\right)^{\frac{1}{p}}&=\left(
\int_{0}^{\infty}x^{\ga}\left|\int_{\Om_n}u^{(n)}(xt_n)\,dt_1\ldots dt_n\right|^pdx\right)^{\frac{1}{p}}\\
&\le\int_{\Om_n}\left(\int_{0}^{\infty}\left|u^{(n)}(xt_n)\right|^px^{\ga}\,dx\right)^{\frac{1}{p}}dt_1\ldots dt_n\\
&=\left(\int_{\Om_n}t_n^{-\frac{\ga+1}{p}}\,dt_1\ldots dt_n\right)\left(\int_{0}^{\infty}\left|u^{(n)}(x)\right|^px^{\ga}\,dx\right)^{\frac{1}{p}}
\end{align*}
and the result follows from Lemma \ref{integral over Omega n}.
\end{proof}
We are now ready to prove Theorem \ref{thm: higher order inequalities}.
\begin{proof}[Proof of Theorem \ref{thm: higher order inequalities}]
By symmetrisation and the substitution $y\mapsto xy$ we have
\begin{align*}
\int_{0}^{\infty}\int_{0}^{\infty}\frac{\left|\Delta_y^nu(x)\right|^p}{|x-y|^{1+nsp}}x^{\al}y^{\be}\,dy\,dx&=\int_{0}^{1}\frac{y^{\al}+y^{\be}}{(1-y)^{1+nsp}}\,dy\int_{0}^{\infty}\frac{\left|\Delta_{xy}^nu(x)\right|^p}{x^{nsp-\al-\be}}\,dx.    
\end{align*}
Observe that
\begin{align*}
\Delta_{xy}^nu(x)&=\sum_{k=0}^{n}(-1)^{n-k}{n\choose k}u\left(x\left(\tfrac{k}{n}+\tfrac{(n-k)y}{n}\right)\right)= \sum_{k=0}^{n}(-1)^{n-k}{n\choose k}u\left(x\left(y+\tfrac{k(1-y)}{n}\right)\right).   
\end{align*}
We now apply Proposition \ref{generalised proposition} with $a=y$, $b=1$, $\de=\tfrac{1-y}{n}$, and $\ga=np(1-s)+\al+\be$. After rearrangement, we obtain \eqref{higher order inequality 1} and \eqref{higher order inequality 2}.

We will now show the optimality of the constants. To this end, choose a nonzero $\eta\in C_c^{\infty}(\R)$ and, for $R>0$, define
$$
u_R(x)=x^{\te}\eta\left(\frac{\log x}{R}\right),
$$
where $\te=\frac{nsp-\al-\be-1}{p}$, so that $\ga=np-1-p\te$. Let $D=x\frac{d}{dx}$, $P(z)=\displaystyle\prod_{j=0}^{n-1}(z+\te-j)$. Inductively, it is easy to check that for smooth $f$
$$
x^n\left(x^{\te}f(\log x)\right)^{(n)}=x^{\te}(P(D))f(\log x).
$$
Thus, we get
$$
\int_{0}^{\infty}\left|u^{(n)}_R(x)\right|^p\,x^{\ga}dx=\int_{\R}\left|P(D)\eta\left(\tfrac{t}{R}\right)\right|^p\,dt.
$$
Each derivative of $\eta(t/R)$ produces a factor $\frac{1}{R}$. If $\te\notin\{0,1,\ldots,n-1\}$, then $P(0)=\te(\te-1)\cdots(\te-n+1)\ne 0$ and 
\begin{equation}\label{PD1}
\int_{\R}\left|P(D)\eta\left(\tfrac{t}{R}\right)\right|^p\,dt=R\left(|P(0)|^p\|\eta\|_p^p+o(1)\right).
\end{equation}
If $\te=n-m$, then $P(0)=0$ and $P'(0)=(-1)^{m-1}(n-m)!(m-1)!$, so
\begin{equation}\label{PD2}
\int_{\R}\left|P(D)\eta\left(\tfrac{t}{R}\right)\right|^p\,dt=R^{1-p}\left(|P'(0)|^p\|\eta'\|_p^p+o(1)\right).
\end{equation}
Let us now focus on the left-hand side. Symmetrisation yields
\begin{align*}
\int_{0}^{\infty}\int_{0}^{\infty}\frac{\left|\Delta_y^n u_R(x)\right|^p}{|x-y|^{1+nsp}}x^{\al}y^{\be}\,dy\,dx=\int_{0}^{1}\frac{y^{\al}+y^{\be}}{(1-y)^{1+nsp}}G_R(y)\,dy,    
\end{align*}
where
\begin{align*}
G_R(y)&=\int_{0}^{\infty}\left|\Delta_{xy}^n u_R(x)\right|^px^{-p\te-1}\,dx\\
&=R\int_{\R}\left|\sum_{k=0}^{n}(-1)^{n-k}{n\choose k}\left(y+\tfrac{k}{n}(1-y)\right)^{\te}\eta\left(t+\tfrac{1}{R}\log\left(y+\tfrac{k}{n}(1-y)\right)\right)\right|^p\,dt.
\end{align*}
Fix $y\in(0,1)$. If $\te\ne n-m$, we have $\frac{G_R(y)}{R}\rightarrow|\varphi_{\ga}(y)|^p\|\eta\|_p^p$. In the case $\te=n-m$, observe first that for all $y\in\R$
\begin{equation}\label{polynomial symmetric}
\sum_{k=0}^{n}(-1)^{n-k}{n\choose k}\left(y+\tfrac{k}{n}(1-y)\right)^{n-m}=0,
\end{equation}
because the left-hand side is an $n$-th order symmetric difference of a polynomial of degree $n-m<n$. Alternatively, \eqref{polynomial symmetric} follows from the combinatorial identity \cite[Section 6.1, (6.19)]{MR1397498}
$$
\sum_{k=0}^{n}(-1)^{n-k}{n\choose k}k^j=0,\quad j\in\{0,1,2,\dots,n-1\}.
$$
Hence, by Taylor's formula, the sum above equals
$$
\frac{1}{R}\left(\psi_{mp-1}(y)\eta'(t)+O(\tfrac{1}{R})\right),
$$
uniformly in $t$ and with support in a fixed compact set. Hence, $R^{p-1}G_R(y)\rightarrow |\psi_{mp-1}(y)|^p\|\eta'\|^p_p$. By Fatou's lemma, we have 
\begin{align*}
\liminf_{R\rightarrow \infty}\frac{1}{R}&\int_{0}^{\infty}\int_{0}^{\infty}\frac{\left|\Delta_y^n u_R(x)\right|^p}{|x-y|^{1+nsp}}x^{\al}y^{\be}\,dy\,dx\ge\mathcal{A}_{s,p,n}^{\al,\be}\|\eta\|_p^p,\quad \te\ne n-m,\\
\liminf_{R\rightarrow \infty}R^{p-1}&\int_{0}^{\infty}\int_{0}^{\infty}\frac{\left|\Delta_y^n u_R(x)\right|^p}{|x-y|^{1+nsp}}x^{\al}y^{\be}\,dy\,dx\ge\mathcal{B}_{p,n,m}^{\al,\be}\|\eta'\|_p^p,\quad \te= n-m.
\end{align*}
Comparing the above limits with \eqref{PD1} and \eqref{PD2}, respectively, we obtain the sharpness of both inequalities. Therefore, the proof is complete.
\end{proof}
\begin{proof}[Proof of Theorem \ref{Thm: fractional Rellich}]
As in the proof of Theorem \ref{thm: higher order inequalities}, we have 
\begin{align*}
\int_{0}^{\infty}\int_{0}^{\infty}&\frac{\left|u(x)+u(y)-2u\left(\tfrac{x+y}{2}\right)\right|^p}{|x-y|^{1+2sp}}x^{\al}y^{\be}\,dy\,dx\\
&=\int_{0}^{1}\frac{y^{\al}+y^{\be}}{(1-y)^{1+2sp}}\,dy\int_{0}^{\infty}\left|u(x)+u(xy)-2u\left(\tfrac{x(1+y)}{2}\right)\right|^{p}x^{\al+\be-2sp}\,dx.
\end{align*}
Let $\xi=2sp-\al-\be$. By the reverse triangle inequality in $L^p$, it holds
\begin{align*}
&\left(\int_{0}^{\infty}\left|u(x)+u(xy)-2u\left(\tfrac{x(1+y)}{2}\right)\right|^{p}x^{-\xi}\,dx\right)^{\frac{1}{p}}\\
&\quad\quad\quad\ge2\left(\int_{0}^{\infty}\left|u\left(\tfrac{x(1+y)}{2}\right)\right|^p x^{-\xi}\,dx\right)^{\frac{1}{p}}-\left(\int_{0}^{\infty}\left|u(xy)\right|^p x^{-\xi}\,dx\right)^{\frac{1}{p}}-\left(\int_{0}^{\infty}\left|u(x)\right|^p x^{-\xi}\,dx\right)^{\frac{1}{p}}\\
&\quad\quad\quad=\left(2\left(\tfrac{1+y}{2}\right)^{\frac{\xi-1}{p}}-y^{\frac{\xi-1}{p}}-1\right)\left(\int_{0}^{\infty}\left|u(x)\right|^p x^{-\xi}\,dx\right)^{\frac{1}{p}}.
\end{align*}
By assumption \eqref{assumption}, we have $\tfrac{\xi-1}{p}=\tfrac{2sp-\al-\be-1}{p}\in(0,1)$. Consequently, the function $y\mapsto y^{\frac{\xi-1}{p}}$ is concave, hence, $2\left(\tfrac{1+y}{2}\right)^{\frac{\xi-1}{p}}-y^{\frac{\xi-1}{p}}-1\ge 0$. Therefore, raising both sides to the power $p$ yields the desired inequality. Sharpness of the constant $\mathcal{A}_{s,p}^{\al,\be}$ follows from Theorem \ref{thm: higher order inequalities} and the sharpness of the classical weighted Rellich inequality \eqref{hardy-rellich-birman}.

\end{proof}

\section{Half-space}\label{Section4}
The next lemma establishes a specific fractional Hardy-type inequality for the functional $I_{s,p}^{\al,\be}(u)$ defined in \eqref{Functional I}.
\begin{lem}\label{unusual Hardy inequality}
Let $0<s<1$, $p\ge 1$, $\al,\be\in(-1,sp)$, $sp\ne\al+\be+1$. Then, for $u\in C_c^1\left(\Rplus\right)$, 
\begin{equation}\label{nonstandard fractional Hardy}
 I_{s,p}^{\al,\be}(u)\ge\frac{\mathcal{D}_{1,s,p}^{\al,\be}}{\kappa_{d,p}}\int_{\Rplus}\frac{|u(x)|^p}{x_d^{sp-\al-\be}}\,dx.  
\end{equation}
\end{lem}
\begin{proof}
Let 
$$
\te=(sp-\al-\be-1)/p,\quad\om(x_d)=x_d^\te,\quad k(x,y)=\frac{|x_d-y_d|^{p(1-s)}}{|x-y|^{d+p}}\frac{x_d^{\al}y_d^{\be}+x_d^{\be}y_d^{\al}}{2}.$$ Integrating over $\R^{d-1}$ and applying \cite[Lemma 10]{MR4705882}, we have
\begin{align*}
2\,\pv&\int_{\Rplus}\left(\om(x_d)-\om(y_d)\right)\left|\om(x_d)-\om(y_d)\right|^{p-2}k(x,y)\,dy=\frac{\mathcal{D}_{1,s,p}^{\al,\be}}{\kappa_{d,p}}\frac{\om(x_d)^{p-1}}{x_d^{sp-\al-\be}}.
\end{align*}
We now apply the ground state representation \cite[Proposition 2.3]{MR2469027}. That ends the proof.
\end{proof}
In order to prove Theorem \ref{thm: hardy on halfspace}, let us first recall the Loss--Sloane formula \cite[Lemma 2.4]{MR2659764}. Let $\Om$ be an open subset of $\R^d$. For $\om\in\Sd$, let $\om^{\perp}=\{x\in\R^d\colon x\cdot\om=0\}$ be the hyperplane orthogonal to $\om$. Let $\mathcal{L}_{\om}$ be the $(d-1)$-dimensional Lebesgue measure on $\om^{\perp}$. Then, for a measurable function $f$,
\begin{align*}
\int_{\Om}\int_{\Om}&\frac{|f(x)-f(y)|^p}{|x-y|^{d+sp}}\,dy\,dx\\
&=\frac{1}{2}\int_{\Sd}d\om\int_{\om^{\perp}}\mathcal{L}_{\om}(dx)\int_{\{x+t\om\in\Om\}}\int_{\{x+r\om\in\Om\}}\frac{|f(x+t\om)-f(x+r\om)|^p}{|r-t|^{1+sp}}\,dt\,dr.
\end{align*}
In the particular case of $\Om$ being a half-space, defining $\Sd_+=\Sd\cap\Rplus$, we have by symmetry
\begin{align*}
  \int_{\Rplus}\int_{\Rplus}&\frac{|f(x)-f(y)|^p}{|x-y|^{d+sp}}\,dy\,dx\\
&=\int_{\Sd_+}d\om\int_{\om^{\perp}}\mathcal{L}_{\om}(dx)\int_{-\frac{x_d}{\om_d}}^{\infty}\int_{-\frac{x_d}{\om_d}}^{\infty}\frac{|f(x+t\om)-f(x+r\om)|^p}{|r-t|^{1+sp}}\,dt\,dr.  
\end{align*}
More generally, if $h$ is a nonnegative, measurable, even function on the unit sphere, the same technique yields the formula
\begin{align}\label{general Loss-Sloane formula}
 \int_{\Rplus}\int_{\Rplus}&\frac{|f(x)-f(y)|^p}{|x-y|^{d+sp}}h\left(\frac{x-y}{|x-y|}\right)x_d^{\al}y_d^{\be}\,dy\,dx\\
 \nonumber&=\int_{\Sd_+}h(\om)\,d\om\int_{\om^{\perp}}\mathcal{L}_{\om}(dx)\\
 &\nonumber\quad\times\int_{-\frac{x_d}{\om_d}}^{\infty}\int_{-\frac{x_d}{\om_d}}^{\infty}\frac{|f(x+t\om)-f(x+r\om)|^p}{|r-t|^{1+sp}}\left(x_d+r\om_d\right)^{\al}\left(x_d+t\om_d\right)^{\be}\,dt\,dr.
\end{align}
The local counterpart of the Loss--Sloane formula reads as follows. By rotation invariance, we have 
$$
|\nabla u(x)|^p=\kappa_{d,p}\int_{\Sd_+}\left|\nabla u(x)\cdot \om\right|^p\,d\om,
$$
which gives
\begin{equation}\label{local Loss-Sloane formula}
\int_{\Rplus} |\nabla u(x)|^p x_d^{\ga}\,dx=\kappa_{d,p}\int_{\Sd_+}d\om\int_{\om^{\perp}}\mathcal{L}_{\om}(dx)\int_{-\frac{x_d}{\om_d}}^{\infty}\left|\frac{\partial}{\partial r}\left(u(x+r\om)\right)\right|^p\left(x_d+r\om_d\right)^{\ga}\,dr.
\end{equation}

\begin{proof}[Proof of Theorem \ref{thm: hardy on halfspace}]
 Assume first that $sp\ne\al+\be+1$. Using \eqref{local Loss-Sloane formula} and \eqref{general Loss-Sloane formula} with $h(z)=|z_d|^{p(1-s)}$, we have 
 \begin{align*}
 &\int_{\Rplus}|\nabla u(x)|^px_d^{p(1-s)+\al+\be}\,dx\\
 &=\kappa_{d,p}\int_{\Sd_+}d\om\int_{\om^{\perp}}\mathcal{L}_{\om}(dx)\int_{-\frac{x_d}{\om_d}}^{\infty}\left|\frac{\partial}{\partial r}\left(u(x+r\om)\right)\right|^p(x_d+r\om_d)^{p(1-s)+\al+\be}\,dr\\
 &=\kappa_{d,p}\int_{\Sd_+}\om_d^{p(1-s)+\al+\be}\,d\om\int_{\om^{\perp}}\mathcal{L}_{\om}(dx)\int_{-\frac{x_d}{\om_d}}^{\infty}\left|\frac{\partial}{\partial r}\left(u(x+r\om)\right)\right|^p\left(r+\frac{x_d}{\om_d}\right)^{p(1-s)+\al+\be}dr\\
 &\ge\left(\frac{|sp-\al-\be-1|}{p}\right)^p\frac{\kappa_{d,p}}{{\mathcal{D}_{1,s,p}^{\al,\be}}}\int_{\Sd_+}\om_d^{p(1-s)+\al+\be}\,d\om\int_{\om^{\perp}}\mathcal{L}_{\om}(dx)\\
 &\quad\times\int_{-\frac{x_d}{\om_d}}^{\infty}\int_{-\frac{x_d}{\om_d}}^{\infty}\frac{|u(x+r\om)-u(x+t\om)|^p}{|r-t|^{1+sp}}\left(r+\frac{x_d}{\om_d}\right)^{\al}\left(t+\frac{x_d}{\om_d}\right)^\be\,dr\,dt\\
 &=\left(\frac{|sp-\al-\be-1|}{p}\right)^p\frac{\kappa_{d,p}}{{\mathcal{D}_{1,s,p}^{\al,\be}}}\int_{\Sd_+}\om_d^{p(1-s)}\,d\om\int_{\om^{\perp}}\mathcal{L}_{\om}(dx)\\
 &\quad\times\int_{-\frac{x_d}{\om_d}}^{\infty}\int_{-\frac{x_d}{\om_d}}^{\infty}\frac{|u(x+r\om)-u(x+t\om)|^p}{|r-t|^{1+sp}}\left(x_d+r\om_d\right)^{\al}\left(x_d+t\om_d\right)^{\be}\,dr\,dt\\
 &=\left(\frac{|sp-\al-\be-1|}{p}\right)^p\frac{\kappa_{d,p}}{\mathcal{D}_{1,s,p}^{\al,\be}}\int_{\Rplus}\int_{\Rplus}\frac{|u(x)-u(y)|^p}{|x-y|^{d+p}}|x_d-y_d|^{p(1-s)}x_d^{\al}y_d^{\be}\,dy\,dx.
 \end{align*}   
 For $sp=\al+\be+1$, the calculations are the same. Therefore, the inequalities \eqref{halfspace inequality 1} (together with the Hardy inequality from Lemma \ref{unusual Hardy inequality}) and \eqref{halfspace inequality 2} are proved. To justify the sharpness, we proceed as follows. We fix a nonnegative function $v\in C_c^1((0,\infty))$ and a function $h\in C_c^1\left(\R^{d-1}\right)$ normalised by $\|h\|_{L^p(\R^{d-1})}=1$, and define 
 $$h_N(x')=N^{\frac{1-d}{p}}h\left(\frac{x'}{N}\right),\quad u_N(x)=h_N(x')v(x_d),\quad N>0.$$ First, observe that 
\begin{align*}
&\int_{\Rplus}\int_{\Rplus}\frac{|u_N(x)-u_N(y)|^p}{|x-y|^{d+p}}|x_d-y_d|^{p(1-s)}x_d^{\al}y_d^{\be}\,dy\,dx\\
&\quad\quad=\int_{0}^{\infty}\int_{0}^{\infty}|x_d-y_d|^{p(1-s)}x_d^{\al}y_d^{\be}\,dy_d\,dx_d\int_{\R^{d-1}}\int_{\R^{d-1}}\frac{\left|h_N(x')v(x_d)-h_N(y')v(y_d)\right|^p}{|x-y|^{d+p}}dy'dx'
\end{align*}
and, by the reverse triangle inequality and polar integration in $\R^{d-1}$,
\begin{align*}
&\int_{\R^{d-1}}\int_{\R^{d-1}}\frac{\left|h_N(x')v(x_d)-h_N(y')v(y_d)\right|^p}{|x-y|^{d+p}}dy'dx'\\
&\ge\left|\left(\int_{\R^{d-1}}\int_{\R^{d-1}}\frac{\left|h_N(x')v(x_d)\right|^p}{|x-y|^{d+p}}dy'dx'\right)^{\frac{1}{p}}-\left(\int_{\R^{d-1}}\int_{\R^{d-1}}\frac{\left|h_N(y')v(y_d)\right|^p}{|x-y|^{d+p}}dy'dx'\right)^{\frac{1}{p}}\right|^p\\
&=\frac{1}{\kappa_{d,p}}\frac{|v(x_d)-v(y_d)|^p}{|x_d-y_d|^{1+p}}.
\end{align*}
On the other hand, by Minkowski's inequality, 
\begin{align*}
&\left(\int_{\Rplus}\left|\nabla u_N(x)\right|^p x_d^{p(1-s)+\al+\be}\,dx\right)^{\frac{1}{p}}\\
&\le\left(\int_{\Rplus}\left|\nabla h_N(x')v(x_d)\right|^px_d^{p(1-s)+\al+\be}\,dx\right)^{\frac{1}{p}}+\left(\int_{\Rplus}\left| h_N(x')v'(x_d)\right|^px_d^{p(1-s)+\al+\be}\,dx\right)^{\frac{1}{p}}\\
&=\frac{1}{N}\|\nabla h\|_{L^p(\R^{d-1})}\left(\int_{0}^{\infty}|v(x)|^p x^{p(1-s)+\al+\be}\,dx\right)^{\frac{1}{p}}+\left(\int_{0}^{\infty}|v'(x)|^p x^{p(1-s)+\al+\be}\,dx\right)^{\frac{1}{p}}.
\end{align*}
Combining these estimates, we arrive at the inequality
\begin{align*}
&\frac{\displaystyle\left(\int_{\Rplus}\left|\nabla u_N(x)\right|^p x_d^{p(1-s)+\al+\be}\,dx\right)^{\frac{1}{p}}}{\displaystyle\left(\int_{\Rplus}\int_{\Rplus}\frac{|u_N(x)-u_N(y)|^p}{|x-y|^{d+p}}|x_d-y_d|^{p(1-s)}x_d^{\al}y_d^{\be}\,dy\,dx\right)^{\frac{1}{p}}}\\
&\le\kappa_{d,p}^{\frac{1}{p}}\frac{\displaystyle\frac{1}{N}\|\nabla h\|_{L^p(\R^{d-1})}\left(\int_{0}^{\infty}|v(x)|^p x^{p(1-s)+\al+\be}\,dx\right)^{\frac{1}{p}}+\left(\int_{0}^{\infty}|v'(x)|^p x^{p(1-s)+\al+\be}\,dx\right)^{\frac{1}{p}}}{\displaystyle\left(\int_{0}^{\infty}\int_{0}^{\infty}\frac{|v(x)-v(y)|^p}{|x-y|^{1+sp}}x^{\al}y^{\be}\,dy\,dx\right)^{\frac{1}{p}}}.
\end{align*}
Letting $N\rightarrow \infty$ we see that the sharpness of the inequalities \eqref{halfspace inequality 1} and \eqref{halfspace inequality 2} follows from the sharpness of the one-dimensional inequalities established in Theorem \ref{thm1}. Thus, the proof is complete.
\end{proof}

\begin{proof}[Proof of Theorem \ref{thm: reverse Hardy on half-space}]
For all $0<s<1$, the statement of the theorem follows from Theorem \ref{thm: hardy on halfspace} and Theorem \ref{Lemma: comparability} in the Appendix. Assume now that $s>1-\tfrac{1}{p}$, which is equivalent to $p(1-s)<1$. By Theorem \ref{thm1}, we have
\begin{align*}
&\int_{\Rplus}\int_{\Rplus}\frac{|u(x)-u(y)|^p}{|x-y|^{d+sp}}x_d^{\al} y_d^{\be}\,dy\,dx\\
&=\int_{\Sd_+}\om_d^{\al+\be}\,d\om\int_{\om^{\perp}}\mathcal{L}_{\om}(dx)\int_{-\frac{x_d}{\om_d}}^{\infty}\int_{-\frac{x_d}{\om_d}}^{\infty}\frac{|u(x+r\om)-u(x+t\om)|^p}{|r-t|^{1+sp}}\left(r+\tfrac{x_d}{\om_d}\right)^{\al}\left(t+\tfrac{x_d}{\om_d}\right)^{\be}\,dt\,dr\\
&\le C_*\int_{\Sd_+}\om_d^{\al+\be}\,d\om\int_{\om^{\perp}}\mathcal{L}_{\om}(dx)\int_{-\frac{x_d}{\om_d}}^{\infty}\left|\frac{\partial}{\partial r}\left(u(x+r\om)\right)\right|^p\left(r+\tfrac{x_d}{\om_d}\right)^{\al+\be+p(1-s)}\,dr\\
&=C_*\int_{\Rplus}x_d^{\al+\be+p(1-s)}\,dx\int_{\Sd_+}\om_d^{-p(1-s)}\left|\nabla u(x)\cdot\om\right|^p\,d\om,
\end{align*}
where $C_*=\left(\frac{p}{|sp-\al-\be-1|}\right)^p\mathcal{D}^{\al,\be}_{1,s,p}$ if $sp\ne\al+\be+1$ and $C_*=\mathcal{F}_p^{\al,\be}$ otherwise. 

It is well known that, for $a>-1$,
\begin{equation}\label{integral on sphere}
    \int_{\Sd_+}\om_d^{a}\,d\om=\frac{\pi^{\frac{d-1}{2}}\Ga\left(\frac{1+a}{2}\right)}{\Ga\left(\frac{d+a}{2}\right)}.
\end{equation}
For general $p\ge 1$, we now estimate
$$
\int_{\Sd_+}\om_d^{-p(1-s)}\left|\nabla u(x)\cdot\om\right|^p\,d\om\le|\nabla u(x)|^p\int_{\Sd_+}\om_d^{-p(1-s)}\,d\om
$$
and apply \eqref{integral on sphere}. For $p=2$, let us first consider 
$$
I(e)=\int_{\Sd_+}\om_d^{-2(1-s)}|e\cdot\om|^2\,d\om,
$$
for given $e\in\Sd$. We have
\begin{align*}
I(e)&=\sum_{i=1}^{d}e_i^2\int_{\Sd_+}\om_i^2\om_d^{-2(1-s)}\,d\om+\sum_{i\ne j}e_ie_j\int_{\Sd_+}\om_i\om_j\om_d^{-2(1-s)}\,d\om\\
&=e_d^2\int_{\Sd_+}\om_d^{2s}\,d\om+(1-e_d^2)\int_{\Sd_+}\om_1^2\om_d^{-2(1-s)}\,d\om,
\end{align*}
because the mixed terms vanish by antisymmetry. On the other side,
\begin{align*}
\int_{\Sd_+}\om_{d}^{-2(1-s)}\,d\om&=\sum_{i=1}^{d}\int_{\Sd_+}\om_i^2\om_{d}^{-2(1-s)}\,d\om=(d-1)\int_{\Sd_+}\om_1^2\om_d^{-2(1-s)}\,d\om+\int_{\Sd_+}\om_d^{2s}\,d\om,
\end{align*}
which, after subtracting and applying \eqref{integral on sphere} together with $\Ga(z+1)=z\Ga(z)$, gives
$$
\int_{\Sd_+}\om_1^2\om_d^{-2(1-s)}\,d\om=\frac{\pi^{\frac{d-1}{2}}}{d-1}\left(\frac{\Ga\left(\frac{2s-1}{2}\right)}{\Ga\left(\frac{d+2s-2}{2}\right)}-\frac{\Ga\left(\frac{2s+1}{2}\right)}{\Ga\left(\frac{d+2s}{2}\right)}\right)=\frac{\pi^{\frac{d-1}{2}}}{(2s-1)}\frac{\Ga\left(\frac{2s+1}{2}\right)}{\Ga\left(\frac{d+2s}{2}\right)}.
$$
Consequently, 
\begin{align*}
I(e)=\frac{\pi^{\frac{d-1}{2}}\Ga\left(\frac{2s+1}{2}\right)}{\Ga\left(\frac{d+2s}{2}\right)}\left(e_d^2+\frac{1-e_d^2}{2s-1}\right)\le\frac{\pi^{\frac{d-1}{2}}}{(2s-1)}\frac{\Ga\left(\frac{2s+1}{2}\right)}{\Ga\left(\frac{d+2s}{2}\right)}.
\end{align*}
Hence, 
$$
\int_{\Sd_+}\om_d^{-2(1-s)}\left|\nabla u(x)\cdot\om\right|^2\,d\om\le|\nabla u(x)|^2\frac{\pi^{\frac{d-1}{2}}}{(2s-1)}\frac{\Ga\left(\frac{2s+1}{2}\right)}{\Ga\left(\frac{d+2s}{2}\right)}
$$
and the proof is complete.
\end{proof}

\section{Appendix}

The purpose of this section is to show comparability between the nonlocal functional defined in \eqref{Functional I} and the weighted Gagliardo seminorm. We would like to point out that in the unweighted case $\al=\be=0$, this is a special case of a more general result obtained by Dyda \cite[Theorem 1(b)]{MR2215170}, with $\mu(z)=\left(|z_d|/|z|\right)^{p(1-s)}$. Related comparability theorems for nonlocal forms are available in \cite{MR3960670, MR4675974,MR3667439,MR4249694}.
\begin{thm}\label{Lemma: comparability}
Let 
\begin{align*}
J(u)&=\int_{\Rplus}\int_{\Rplus}\frac{|u(x)-u(y)|^p}{|x-y|^{d+sp}}x_d^{\al} y_d^{\be}\,dy\,dx,\\
I(u)&=\int_{\Rplus}\int_{\Rplus}\frac{|u(x)-u(y)|^p}{|x-y|^{d+p}}|x_d-y_d|^{p(1-s)}x_d^{\al} y_d^{\be}\,dy\,dx.
\end{align*}
Then, there exists a constant $K=K(d,s,p,\al,\be)>0$ such that for $d\ge 2$, $p\ge 1$, $\al,\be>-1$, $0<s<1$ and all measurable functions $u$ it holds
$$
J(u)\le K\,I(u).
$$
The constant $K$ may be taken as
$$
K=2^{p(1-s)}+2^{p-1}\left(\frac{7}{2}\right)^{p(1-s)}\left(\frac{7}{4}\right)^{d+sp}7^d \,2^{d-1}\frac{\left|B_{d-1}\right|}{\left|B_{d}\right|}\left(c_{\al}+c_{\be}\right),
$$
where $c_{\ga}=\max\{3\cdot 2^{|\ga|},\tfrac{6}{\ga+1}\}$ and $\left|B_k\right|$ denotes the volume of the unit ball in $\R^k$.
\end{thm}
\begin{proof}
For $x\ne y$, let us denote
$$
\theta(x,y)=\frac{|x_d-y_d|}{|x-y|}\in[0,1].
$$
Clearly
$$
\frac{|x_d-y_d|^{p(1-s)}}{|x-y|^{d+p}}=\frac{\te(x,y)^{p(1-s)}}{|x-y|^{d+sp}}, \quad x\ne y.
$$
Define
\begin{align*}
\Om_1=\left\{(x,y)\in\Rplus\times\Rplus\colon \te(x,y)\ge\frac{1}{2}\right\},\\
\Om_2=\left\{(x,y)\in\Rplus\times\Rplus\colon \te(x,y)<\frac{1}{2}\right\},
\end{align*}
and $J_i(u)=\iint_{\Om_i}\frac{|u(x)-u(y)|^p}{|x-y|^{d+sp}}x_d^{\al}y_d^{\be}\,dy\,dx$, $i=1,2$. Clearly, $J_1(u)\le 2^{p(1-s)}I(u)$, so it suffices to estimate $J_2(u)$. To this end, for $(x,y)\in\Om_2$ we put $\rho=|x-y|$ and define
$$
B_{x,y}=B\left(\frac{x+y}{2}+\rho e_d,\frac{\rho}{4}\right).
$$
Observe that $B_{x,y}=B_{y,x}$ and $\left|B_{x,y}\right|=|B_d|\left(\tfrac{\rho}{4}\right)^d$. We now claim that for $z\in B_{x,y}$
\begin{align*}
(i)&\quad\quad z_d-x_d,\,z_d-y_d\in\left(\frac{\rho}{2},\frac{3\rho}{2}\right),\text{ in particular }z\in\Rplus ;\\
(ii)&\quad\quad|z-x|,\,|z-y|\in\left(\frac{\rho}{2},\frac{7\rho}{4}\right);\\
(iii)&\quad\quad \theta(x,z)>\frac{2}{7},\,\te(z,y)>\frac{2}{7}.
\end{align*}
Indeed, $z=\frac{x+y}{2}+\rho e_d+w$ with $|w|<\frac{\rho}{4}$. Consequently, 
$$
z_d-x_d=\frac{y_d-x_d}{2}+\rho+w_d,
$$
hence, $\frac{\rho}{2}=\rho-\frac{\rho}{4}-\frac{\rho}{4}<z_d-x_d<\rho+\frac{\rho}{4}+\frac{\rho}{4}=\frac{3\rho}{2}$, which proves (i). Next, $|z-x|\le\frac{|x-y|}{2}+\rho+|w|<\frac{7\rho}{4}$ and $|z-x|\ge z_d-x_d>\tfrac{\rho}{2}$, which gives (ii). Finally, $\te(x,z)=\frac{z_d-x_d}{|x-z|}>\frac{\rho/2}{7\rho/4}=\frac{2}{7}$ and we obtain (iii). The conclusion for $y$ in place of $x$ follows from symmetry.

Let $(x,y)\in\Om_2$. For $z\in B_{x,y}$, we have
$$
|u(x)-u(y)|^p\le 2^{p-1}\left(|u(x)-u(z)|^p+|u(z)-u(y)|^p\right).
$$
Averaging over $z\in B_{x,y}$ gives
$$
|u(x)-u(y)|^p\le\frac{2^{p-1}}{\left|B_{x,y}\right|}\int_{B_{x,y}}\left(|u(x)-u(z)|^p+|u(z)-u(y)|^p\right)\,dz.
$$
We now multiply both sides by $\boldsymbol{1}_{\Om_2}(x,y)x_d^{\al}y_d^{\be}|x-y|^{-d-sp}$ and integrate over $\Rplus\times\Rplus$. Thus, we obtain
$$
J_2(u)\le 2^{p-1}(T_1+T_2),
$$
where
\begin{align*}
T_1&=\int_{\Rplus}\int_{\Rplus}|u(x)-u(z)|^px_d^{\al}\Psi_{\be}(x,z)\,dz\,dx,\\
T_2&=\int_{\Rplus}\int_{\Rplus}|u(z)-u(y)|^py_d^{\be}\Psi_{\al}(y,z)\,dz\,dy
\end{align*}
and, for $\ga\in\R$, $\xi,z\in\Rplus$,
$$
\Psi_{\ga}(\xi,z)=\int_{\Rplus}\boldsymbol{1}_{\Om_2}(\xi,\eta)\boldsymbol{1}_{B_{\xi,\eta}}(z)\frac{\eta_d^{\ga}}{|\xi-\eta|^{d+sp}\left|B_{\xi,\eta}\right|}\,d\eta.
$$
We need to bound the function $\Psi_{\ga}$. To this end, observe first that for $\ga>-1$, $r>0$ and $\ze>\tfrac{2r}{7}$ it holds
\begin{equation}\label{technical bound}
  \int_{\max\{0,\ze-3r\}}^{\ze-\frac{2r}{7}}t^{\ga}\,dt\le c_{\ga}r\ze^{\ga},  
\end{equation}
where $c_{\ga}=\max\left\{3\cdot 2^{|\ga|},\tfrac{6}{\ga+1}\right\}$. Indeed, if $\ze\ge 6r$, then $(\ze-3r, \ze-\tfrac{2r}{7})\subset [\tfrac{\ze}{2},\ze]$ and on the last interval $t^{\ga}\le 2^{|\ga|}\ze^{\ga}$, hence
$$
\int_{\max\{0,\ze-3r\}}^{\ze-\frac{2r}{7}}t^{\ga}\,dt\le3r\cdot 2^{|\ga|}\ze^{\ga}.
$$
For $\ze<6r$ we have
$$
\int_{\max\{0,\ze-3r\}}^{\ze-\frac{2r}{7}}t^{\ga}\,dt\le\int_{0}^{\ze}t^{\ga}\,dt=\frac{\ze^{\ga+1}}{\ga+1}<\frac{6r}{\ga+1}\ze^{\ga}.
$$
We now claim that for $\ga>-1$, $\xi,z\in\Rplus$, $\xi\ne z$, $r=|\xi-z|$ it holds
\begin{equation}\label{bound for psi}
\Psi_{\ga}(\xi,z)\le K_{\ga}\frac{z_d^{\ga}}{|\xi-z|^{d+sp}}\boldsymbol{1}_{\left\{\te(\xi,z)>\frac{2}{7}\right\}},
\end{equation}
where
$$
K_{\ga}=\left(\frac{7}{4}\right)^{d+sp}7^{d}2^{d-1}\frac{\left|B_{d-1}\right|}{\left|B_{d}\right|}
c_{\ga}.$$
To see this, for given $(\xi,z)$ let $Y=\left\{\eta\in\Rplus\colon(\xi,\eta)\in\Om_2,\,z\in B_{\xi,\eta}\right\}$. If $Y=\emptyset$, then $\Psi_{\ga}(\xi,z)=0$. Otherwise, from (iii) above we have $\te(\xi,z)>\tfrac{2}{7}$. Fix $\eta\in Y$ and put $\rho=|\xi-\eta|$. By (ii), we have $\frac{\rho}{2}<r<\frac{7\rho}{4}$, hence $\frac{4r}{7}<\rho<2r$. As a consequence, 
$$
|\xi-\eta|^{-d-sp}<\left(\frac{7}{4r}\right)^{d+sp},
$$
$$
\frac{1}{\left|B_{\xi,\eta}\right|}=\frac{1}{|B_d|}\left(\frac{4}{\rho}\right)^d<\frac{1}{|B_d|}\left(\frac{7}{r}\right)^d
$$
and $|\eta'-\xi'|\le|\eta-\xi|<2r$ (here we have $\eta=(\eta',\eta_d),\,\xi=(\xi',\xi_d)$ with $\eta',\xi'\in\R^{d-1}$). Also, by (i), $\frac{\rho}{2}<z_d-\eta_d<\frac{3\rho}{2}$, hence $z_d-3r<\eta_d<z_d-\frac{2r}{7}$; since $\eta_d>0$, this also implies $z_d>\frac{2r}{7}$. To summarise, we have shown that
$$
Y\subset\left\{\eta\colon|\eta'-\xi'|<2r,\,\max\left\{0,z_d-3r\right\}<\eta_d<z_d-\frac{2r}{7}\right\}.
$$
Applying \eqref{technical bound} with $\ze=z_d$, we obtain
$$
\int_{Y}\eta_d^{\ga}\,d\eta\le\left|B_{d-1}\right|(2r)^{d-1}\int_{\max\left\{0,z_d-3r\right\}}^{z_d-\frac{2r}{7}}t^{\ga}\,dt\le\left|B_{d-1}\right| 2^{d-1}c_{\ga}r^d z_d^{\ga}.
$$
Combining the above estimates, we arrive at \eqref{bound for psi}. Finally, since $\te(a,b)>\tfrac{2}{7}$ implies $|a-b|^{-d-sp}\le(7/2)^{p(1-s)}|a_d-b_d|^{p(1-s)}|a-b|^{-d-p}$, we have
$$
T_1\le K_{\be}\int_{\Rplus}\int_{\Rplus}\frac{|u(x)-u(z)|^p}{|x-z|^{d+sp}}x_d^{\al}z_d^{\be}\boldsymbol{1}_{\left\{\te(x,z)>\tfrac{2}{7}\right\}}\,dz\,dx\le K_{\be}\left(\frac{7}{2}\right)^{p(1-s)}I(u)
$$
and similarly
$$
T_2\le K_{\al}\left(\frac{7}{2}\right)^{p(1-s)}I(u).
$$
The proof is now complete.

\end{proof}

\end{document}